\documentclass[12pt,a4paper]{amsart}
\usepackage[english]{babel}
\usepackage[T1]{fontenc}
\usepackage[utf8]{inputenc}
\usepackage{amsmath,amssymb,amsthm,mathtools}
\usepackage{mathrsfs}
\usepackage{graphicx}
\usepackage{cite}
\usepackage{indentfirst}
\IfFileExists{ot1patch.sty}{\usepackage{ot1patch}}{}
\usepackage[hidelinks]{hyperref}
\hypersetup{pdftitle={On the Attainment of the Łojasiewicz Exponent},
  pdfsubject={Attainment on coordinate polar curves}}
\calclayout
\newtheorem{theorem}{Theorem}[section]
\newtheorem{lemma}[theorem]{Lemma}

\theoremstyle{remark}

\theoremstyle{definition}

\newtheorem{example}[theorem]{Example}

\newcommand{\R}{\mathbb{R}}
\newcommand{\C}{\mathbb{C}}

\newcommand{\norm}[1]{\left\lVert #1 \right\rVert}
\newcommand{\abs}[1]{\left\lvert #1 \right\rvert}

\newcommand{\ord}{\operatorname{ord}_0}
\begin{document}
\title[Attainment of the {\L}ojasiewicz exponent]{On the Attainment of the {\L}ojasiewicz Exponent}
 \author{Ramzen Dzhafarov}
 \address{Jagiellonian University, Faculty of Mathematics and Computer Science, Institute of Mathematics, Doctoral School of Exact and Natural Sciences, \L ojasiewicza 6, 30-348 Krak\'ow, Poland, ORCID 0009-0002-7224-0997} 
\email{%
\begin{tabular}[t]{@{}l@{}}
ramzen.dzhafarov@doctoral.uj.edu.pl,\\
ramzen.dzhafarov@gmail.com
\end{tabular}%
}
% \address{Institution and postal address}
% \email{Email address}
\date{}

\begin{abstract}
Let \(f\) be a holomorphic germ with an isolated critical point at the
origin. We prove that the {\L}ojasiewicz exponent of its gradient is
attained on an analytic arc on which all but one of the partial derivatives
vanish identically. For a real analytic germ with an isolated zero,
the same conclusion follows from Gwo\'zdziewicz's theorem on polar
directions. For a real analytic germ with an isolated critical point
and Hessian of corank at most one, we construct a regular attaining arc
and show that the exponent is an integer.
\end{abstract}
\maketitle
\raggedbottom
\relpenalty=10000
\binoppenalty=10000
\setlength{\emergencystretch}{1.5em}

\section{Introduction}

For an analytic function \(f\) with an isolated critical point at the
origin, the {\L}ojasiewicz exponent of its gradient measures how rapidly
\(\norm{\nabla f(z)}\) can tend to zero relative to \(\norm{z}\).
We study when this exponent is attained along an analytic arc on which
all but one of the partial derivatives vanish identically.

Let \(f:(\mathbb K^n,0)\to(\mathbb K,0)\) be an analytic germ over
\(\mathbb K=\R\) or \(\C\). In fixed coordinates \(z_1,\ldots,z_n\),
write \(\nabla f=(f_{z_1},\ldots,f_{z_n})\).
For a set germ \(T\) at the origin, the {\L}ojasiewicz exponent of the
gradient on \(T\), denoted by \(L_T(f)\), is the infimum of all
\(\lambda\ge0\) for which there exist \(c,\rho>0\) such that
\begin{equation}\label{eq:def-L}
 \norm{\nabla f(z)}\ge c\norm{z}^{\lambda}
 \qquad (z\in T,\quad 0<\norm{z}<\rho).
\end{equation}
For \(T=\mathbb K^n\) we write \(L_0(f)=L_{\mathbb K^n}(f)\).
We use the Euclidean norm unless otherwise indicated.

Let \(e_i\) be the \(i\)-th coordinate vector and set
\begin{equation}\label{eq:def-polars}
 P_i=(\nabla f)^{-1}(\mathbb K e_i)
     =\{z:f_{z_j}(z)=0 \ (j\ne i)\},\qquad S=\bigcup\limits_{i=1}^{n}P_i .
\end{equation}
The planar case goes back to the work of Ch\k{a}dzy\'nski and
Krasi\'nski on mappings in two variables \cite{CK88}. They later proved
that, for a holomorphic mapping \(F=(F_1,\ldots,F_m)\)
in dimension \(n\ge2\), the union \(\{F_1\cdots F_m=0\}\)
determines the ambient exponent \cite[Theorem~1]{CK}. For
\(F=(f_x,f_y)\) this union is exactly \(P_x\cup P_y\). For
\(F=(f_x,f_y,f_z)\) it is the union of the three hypersurfaces
\(\{f_x=0\}\), \(\{f_y=0\}\) and \(\{f_z=0\}\).
The set \(S\) in \eqref{eq:def-polars} is the union of their pairwise
intersections. Brzostowski and Rodak formulate the
fixed-coordinate assertion in arbitrary dimension in
\cite[%Section~2.2, 
Conjecture~I
%, formula~(2)
]{BR}.

For a one-variable analytic
germ, \(\ord\) denotes the least degree with nonzero coefficient in its
Taylor expansion, with \(\ord 0=+\infty\). For a vector germ it denotes
the minimum of the orders of the components. If a nonzero vector germ
\(a(t)\) vanishes at \(0\), factoring its first nonzero power gives
\(a(t)=t^{\ord a}v(t)\) with \(v(0)\ne0\). Hence
\(\norm{a(t)}\asymp |t|^{\ord a}\), where \(\asymp\) denotes bounds
in both directions by positive constant multiples near \(0\).
An analytic arc \(\beta:(\mathbb K,0)\to(T,0)\) \emph{attains} the
ambient exponent if it is nonconstant and
\begin{equation}\label{eq:def-arc}
 \frac{\ord(\nabla f\circ\beta)}{\ord\beta}=L_0(f).
\end{equation}
Along a nonconstant arc through an isolated critical point,
\[
 \frac{\norm{\nabla f(\beta(t))}}{\norm{\beta(t)}^\lambda}
 \asymp |t|^{\ord(\nabla f\circ\beta)-\lambda\ord\beta}.
\]
The ratio is bounded away from zero if and only if
\(\ord(\nabla f\circ\beta)\le\lambda\,\ord\beta\). Thus the order quotient
in \eqref{eq:def-arc} is the exponent on the arc. If the arc lies
in \(P_i\), restriction gives
\[
 \frac{\ord(\nabla f\circ\beta)}{\ord\beta}
 \le L_{P_i}(f)\le L_S(f)\le L_0(f).
\]
Thus one attaining arc in \(P_i\) gives \(L_{P_i}(f)=L_S(f)=L_0(f)\).
More generally, \(L_S(f)=\max_i L_{P_i}(f)\). The inequality
\(L_S(f)\ge\max_i L_{P_i}(f)\) follows by restriction. Every exponent
strictly above the maximum works on the union by taking the smallest of
the finitely many constants and radii in \eqref{eq:def-L}.

In Section~\ref{sec:complex} we compare the gradient at a point of a
coordinate slice with its value at a critical point of the slice or on
its boundary. For real germs with an isolated zero, Section~\ref{sec:real}
uses Gwo\'zdziewicz's theorem on polar directions \cite{Gwo}. Under the
rank hypothesis of Section~\ref{sec:real-rank}, we use \(n-1\) partial
derivatives as local coordinates and obtain a regular attaining arc.

\section{Holomorphic germs with an isolated critical point}\label{sec:complex}

\begin{theorem}\label{thm:complex}
Let $f:(\C^n,0)\to(\C,0)$ be holomorphic, with an isolated critical
point at the origin. In any fixed linear coordinates there exist an
index $i$ and a nonconstant holomorphic arc
$\beta:(\C,0)\to(P_i,0)$ such that
\[
  \frac{\ord(\nabla f\circ\beta)}{\ord\beta}=L_0(f).
\]
In particular, for $S=\displaystyle\bigcup\limits_{i=1}^nP_i$ one has
$L_0(f)=\max_i L_{P_i}(f)=L_S(f)$.
\end{theorem}

For each choice of \(x=z_i\), write \(z=(x,w)\), where \(w\) consists of
the remaining coordinates, and put \(f_w=(f_{z_j})_{j\ne i}\).

\begin{lemma}\label{lem:logderivative}
If $f:(\C^n,0)\to(\C,0)$ is holomorphic, there is a constant $C\ge1$
such that, near the origin,
\begin{align}
  |f(z)|&\le C\norm{z}\,\norm{\nabla f(z)},\label{eq:complex-boch}\\
  |x|\,|f_x(x,w)|&\le
     C\bigl(|f(x,w)|+\norm{w}\,\norm{f_w(x,w)}\bigr)
     \label{eq:complex-log}
\end{align}
for every choice of $x$.
\end{lemma}

\begin{proof}
Put $A_0=f$ and $A_j=z_j f_{z_j}$ for $1\le j\le n$. We claim that
for each $i\in\{0,\ldots,n\}$ there is a local bound
\begin{equation}\label{eq:complex-anyterm}
   |A_i|\le C\sum\limits_{j\ne i}|A_j|.
\end{equation}
If the bound fails for some $i$, then for each sufficiently large
integer $\nu$ we can choose $z_\nu$ with $\norm{z_\nu}<1/\nu$ and
\[
 |A_i(z_\nu)|>\nu\sum\limits_{j\ne i}|A_j(z_\nu)|.
\]
In particular $A_i(z_\nu)\ne0$ and each ratio
$|A_j(z_\nu)/A_i(z_\nu)|$ is less than $1/\nu$.
In the variables $(z,y)$ consider the equations $A_j(z)=y_j A_i(z)$
for $j\ne i$. There are $n$ ratio variables, so $(z,y)\in\C^{2n}$.
The points \(z_\nu\) together with their ratios approach \((0,0)\)
in this analytic set with \(A_i(z_\nu)\ne0\).
Complex curve selection \cite[%Ch.~IV, 
Remark~2.2
%(c)
]{Ruiz} therefore gives
a holomorphic arc \((z(t),y(t))\) through \((0,0)\) satisfying the
ratio equations and \(A_i\circ z\not\equiv0\). On this arc
$A_j\circ z=y_j(A_i\circ z)$ for every $j\ne i$. Each $y_j$ either
vanishes identically or has order at least one, since $y_j(0)=0$.
Consequently $A_i\circ z$ is the unique term of least order.

For a one-variable holomorphic germ $u$ vanishing at $0$,
$tu'(t)$ has the same order as $u$. Indeed, if
$u(t)=a_k t^k+a_{k+1}t^{k+1}+\cdots$ with $k\ge1$ and $a_k\ne0$, then
$tu'(t)=ka_k t^k+(k+1)a_{k+1}t^{k+1}+\cdots$. For the zero germ both
orders are infinite. Applying this to $f\circ z$ and to each $z_j$,
and using the chain rule, gives
\[
  t(f\circ z)'(t)=\sum\limits_{j=1}^n f_{z_j}(z(t))\,t z_j'(t).
\]
The terms on the two sides have precisely the orders of
$A_0\circ z$ and $A_j\circ z$, $1\le j\le n$, respectively.
Only one term contributes to the coefficient of the lowest power of $t$,
so it cannot cancel. This contradiction proves \eqref{eq:complex-anyterm}.
For $i=0$, Cauchy--Schwarz bounds the sum on the right by
$\norm{z}\,\norm{\nabla f(z)}$. For $x=z_i$ with $i\ge1$, the term
$A_0$ contributes $|f|$ and the remaining sum satisfies
\[
 \sum\limits_{j\ne i,\ j\ge1}|z_j|\,|f_{z_j}|
 \le \Big(\sum\limits_{j\ne i}|z_j|^2\Big)^{1/2}
      \Big(\sum\limits_{j\ne i}|f_{z_j}|^2\Big)^{1/2}
 =\norm{w}\,\norm{f_w}.
\]
Taking the largest of the finitely many constants and a common
neighbourhood proves both estimates.
\end{proof}

\begin{lemma}\label{lem:complex-slice}
Suppose $n\ge2$. There are constants $K,\rho>0$, depending only on
$f$, with the following property. For any choice of $x$, any
$0<|x|\le R<\rho$, and any $\norm{w_0}\le R$, there is $b\in\C^{n-1}$
with $\norm{b}\le R$ such that
\begin{gather}
  f_w(x,b)=0\quad\mathrm{or}\quad\norm{b}=R,\label{eq:complex-alternative}\\
  \norm{\nabla f(x,b)}
     \le K\frac{R}{|x|}\norm{\nabla f(x,w_0)}.\label{eq:complex-slice}
\end{gather}
\end{lemma}

\begin{proof}
Take $\rho$ small enough that Lemma~\ref{lem:logderivative} applies
on all the closed slices under consideration. Fix $x,R$, write
$h(w)=f(x,w)$, and put $a(w)=h(w)-w\cdot\nabla h(w)$, where the dot
denotes the complex bilinear pairing. The affine Taylor polynomial of
$h$ at $w$, evaluated at a variable $\xi$, is
$a(w)+\xi\cdot\nabla h(w)$. Its constant term and its linear term on
$\norm{\xi}\le R$ suggest minimizing the quantity
\[
  J(w)=|a(w)|+R\norm{\nabla h(w)}
  \qquad(\norm{w}\le R).
\]
Since $h(w)=a(w)+w\cdot\nabla h(w)$ and $\norm{w}\le R$, we have
$|h(w)|\le J(w)$. Also $R\norm{\nabla h(w)}\le J(w)$ by definition.
Thus \eqref{eq:complex-log} gives $|x|\,|f_x(x,w)|\le 2CJ(w)$.
The transverse part satisfies $|x|\,\norm{f_w(x,w)}\le J(w)$ because
$|x|\le R$. Adding these bounds and using
$\norm{\nabla f}\le |f_x|+\norm{f_w}$ proves the first inequality in
\begin{equation}\label{eq:complex-sandwich}
 \frac{|x|}{2C+1}\norm{\nabla f(x,w)}
   \le J(w)\le (\sqrt{2}C+2)R\norm{\nabla f(x,w)}.
\end{equation}
For the second, use
$J(w)\le |f(x,w)|+2R\norm{f_w(x,w)}$ and apply
\eqref{eq:complex-boch} with $\norm{(x,w)}\le\sqrt{2}R$.

Choose a minimizer $b$ with largest norm among all minimizers, which
is possible by compactness. Suppose $\norm{b}<R$ and
$v=\nabla h(b)\ne0$. Apply \eqref{eq:complex-boch} to the germ
$g(\eta)=h(b+\eta)-h(b)-\eta\cdot v$. Since
$\nabla g(w-b)=\nabla h(w)-v$, we obtain, near $b$,
\[
 |a(w)-a(b)|
 \le \bigl(C_b\norm{w-b}+\norm{w}\bigr)\norm{\nabla h(w)-v}.
\]
Indeed, $a(w)-a(b)=g(w-b)-w\cdot(\nabla h(w)-v)$.
Fix $D$ with $\norm{b}<D<R$ and shrink the neighbourhood until
\begin{equation}\label{eq:complex-slope}
   |a(w)-a(b)|\le D\norm{\nabla h(w)-v}.
\end{equation}
This is possible since $C_b\norm{w-b}+\norm{w}$ tends to $\norm{b}$
as $w\to b$.

The equations $\nabla h(w)=\mu v$ define an analytic germ through
$(b,1)$ of dimension at least one, since there are $n-1$ equations
in $n$ variables \cite[
%Ch.~II, 
Thm.~6.2]{Demailly}. A solution with
$w=b$ necessarily has $\mu=1$. Thus there are solutions arbitrarily
near $(b,1)$ on which some fixed coordinate $w_j-b_j$ is nonzero.
Curve selection gives a holomorphic arc $(W(s),\mu(s))$ through
$(b,1)$ on which $W$ is nonconstant and $\nabla h(W(s))=\mu(s)v$.
Choose its parameter disk so that $W(s)$ stays in the ball and
\eqref{eq:complex-slope} holds there.

If $\mu$ is nonconstant, its image contains a neighbourhood of
$\mu(0)=1$ by the open mapping theorem. Take $s$ with
$\mu(s)=1-\delta$ for some $0<\delta<1$. At $w=W(s)$ we then have
$\nabla h(w)=(1-\delta)v$, so \eqref{eq:complex-slope} gives
\[
 \begin{aligned}
 J(w)-J(b)&=|a(w)|-|a(b)|+R(\norm{\nabla h(w)}-\norm{v})\\
 &\le |a(w)-a(b)|-R\delta\norm{v}\\
 &\le (D-R)\delta\norm{v}<0,
 \end{aligned}
\]
contradicting minimality. If $\mu\equiv1$, \eqref{eq:complex-slope}
shows that $a(W(s))=a(b)$. Thus every $W(s)$ is a minimizer and
$\norm{W(s)}\le\norm{W(0)}$. A holomorphic vector attaining a local
maximum of its Euclidean norm is constant. Indeed, the mean of
$\norm{W(s)}^2$ on $|s|=r$ is
$\displaystyle\sum\limits_{k\ge0}\norm{c_k}^2 r^{2k}$ when $W(s)=\displaystyle\sum\limits_{k\ge0}c_k s^k$.
The bound by $\norm{c_0}^2$ forces $c_k=0$ for $k\ge1$, again a
contradiction. Consequently $b$ satisfies \eqref{eq:complex-alternative}.
Applying \eqref{eq:complex-sandwich} at $b$ and $w_0$ and using
$J(b)\le J(w_0)$ proves \eqref{eq:complex-slice} with
$K=(2C+1)(\sqrt{2}C+2)$, independently of the slice.
\end{proof}

\begin{proof}[Proof of Theorem~\ref{thm:complex}]
For $n=1$, the identity arc gives $L_0(f)=\ord f'$ on $P_1$.
Let $n\ge2$. Each $P_i$ is a curve germ. Indeed, its $n-1$ defining
equations give every irreducible component through $0$ dimension at
least one. On such a component the remaining derivative $f_{z_i}$
has zero set $\{0\}$ by isolation of the critical point. If the component
has dimension $d$, the zero set of this derivative on it has dimension
$d-1$ by the hypersurface dimension theorem
\cite[
%Ch.~II, 
Thm.~6.2]{Demailly}. Thus $d-1=0$.

Put $\ell=\max_i L_{P_i}(f)$. The gradient has an isolated zero on
$\C^n$ and on each curve $P_i$. Proposition~1 of \cite{CK} therefore
gives \eqref{eq:def-L} at the exponents $L_0(f)$ and $L_{P_i}(f)$
themselves, all of which are finite. We take a common radius for these
finitely many bounds. Restriction gives $\ell\le L_0(f)$. Also
$\nabla f(0)=0$ and the Hessian is bounded near $0$, so integration along
the segment from $0$ to $z$ gives
\[
  \nabla f(z)=\int_0^1 D^2f(sz)z\,ds,\qquad
  \norm{\nabla f(z)}\le \sup_{\norm{u}\le\norm{z}}\norm{D^2f(u)}\,\norm{z}.
\]
Along any $P_i$ we therefore have
$c_i\norm{z}^{L_{P_i}(f)}\le M\norm{z}$ for small nonzero $z$.
If $L_{P_i}(f)<1$, division by $\norm{z}^{L_{P_i}(f)}$ and passage
to the limit would give $c_i\le0$. Thus $1\le\ell\le L_0(f)$.

Suppose $\ell<L_0(f)$ and put $\alpha=\ell/L_0(f)\in(0,1)$. For any small
$z_0\ne0$, let $x=z_i$ be a coordinate of largest modulus and write
$z_0=(x,w_0)$. The two alternatives of Lemma~\ref{lem:complex-slice}
suggest matching the powers $R^{L_0(f)}$ and $|x|^\ell$. This determines
$R=|x|^\alpha$. For $0<|x|<1$ we have $|x|\le R$, and the choice of
the largest coordinate gives
\[
 \frac{\norm{w_0}}{R}\le\sqrt{n-1}\,|x|^{1-\alpha}\longrightarrow0.
\]
Thus the lemma supplies $b$. If $f_w(x,b)=0$, then $(x,b)\in P_i$.
Since $\norm{(x,b)}\ge|x|$ and $L_{P_i}(f)\le\ell$, we have
\[
 \norm{\nabla f(x,b)}
 \ge c_i\norm{(x,b)}^{L_{P_i}(f)}
 \ge c_i|x|^{L_{P_i}(f)}\ge c_i|x|^\ell .
\]
If $\norm{b}=R$, then $\norm{(x,b)}\ge R$, so the ambient inequality gives
\[
 \norm{\nabla f(x,b)}\ge c\norm{(x,b)}^{L_0(f)}\ge cR^{L_0(f)}=c|x|^\ell.
\]
Since $\norm{(x,b)}\le\sqrt{2}R\to0$, both estimates hold for all
sufficiently small $z_0$. With the smallest of the finitely many
constants, \eqref{eq:complex-slice} gives
\[
 \norm{\nabla f(z_0)}
  \ge \frac{|x|}{KR}\,c'|x|^\ell
  =\frac{c'}{K}|x|^{\ell+1-\alpha}
  \ge c''\,\norm{z_0}^{\ell+1-\alpha}.
\]
The last step uses $|x|\ge\norm{z_0}/\sqrt{n}$. Since
$\ell=\alpha L_0(f)$ and $L_0(f)>\ell\ge1$, we have
$L_0(f)-(\ell+1-\alpha)=(L_0(f)-1)(1-\alpha)>0$. This contradicts the
definition of $L_0(f)$, so some $P_i$ has exponent $L_0(f)$. Proposition~1
of \cite{CK} gives a holomorphic arc $\beta$ in this $P_i$ on which
$\norm{\nabla f\circ\beta}$ is bounded above and below by positive
multiples of $\norm{\beta}^{L_0(f)}$. Comparing the first nonzero powers
of the parameter gives the stated order quotient. Finally,
$P_i\subset S\subset\C^n$ gives $L_0(f)=L_S(f)$.
\end{proof}

\section{Real analytic germs with an isolated zero}\label{sec:real}

Let $n\ge2$. If a real analytic germ $f:(\R^n,0)\to(\R,0)$ has an
isolated zero, then $f$ has constant sign on a sufficiently small punctured
ball, which is connected. Thus $0$ is a strict local extremum and
$\nabla f(0)=0$. The critical point is also isolated
\cite[proof of Theorem~1.3, Claim~4]{Gwo}. Indeed, if other critical
points accumulated at $0$, real analytic curve selection
\cite[%Ch.~IV, 
Remark~4.3(c)]{Ruiz} would give an analytic arc $a$
with $a(0)=0$, $a(t)\ne0$ and $\nabla f(a(t))=0$ for all small $t>0$.
Along this arc,
\[
 (f\circ a)'(t)=\sum\limits_{j=1}^n f_{x_j}(a(t))a'_j(t)=0 .
\]
Thus $f(a(t))=f(a(0))=0$, contradicting the isolation of the zero of $f$.

\begin{theorem}\label{thm:real-zero}
Let $f$ be a real analytic function germ at the origin of $\R^n$, with
$n\ge2$. If $f$ has an isolated zero at the origin,
there are an index $i$ and a nonconstant real analytic arc $\beta$ in $P_i$
through $0$ such that
\[
 L_0(f)=L_S(f)=L_{P_i}(f)
     =\frac{\ord(\nabla f\circ\beta)}{\ord\beta}.
\]
\end{theorem}

\begin{proof}
For $v\ne0$ put $\Gamma_v=(\nabla f)^{-1}(\R v)$.
By \cite[Theorem~1.3(ii)]{Gwo} there is a proper linear subspace
$V\subset\R^n$ such that every $v\notin V$ admits a real analytic arc
in $\Gamma_v$ realizing $L_0(f)$. Since the coordinate vectors span
$\R^n$, some $e_i$ lies outside $V$. For this index,
$\Gamma_{e_i}=P_i$ by \eqref{eq:def-polars}. Let $\beta$ be the
attaining arc given by Gwo\'zdziewicz for $v=e_i$. Restriction gives
\[
 \frac{\ord(\nabla f\circ\beta)}{\ord\beta}
       \le L_{P_i}(f)\le L_S(f)\le L_0(f).
\]
The quotient on the left equals \(L_0(f)\), as required.
\end{proof}

In dimension one \(P_1=\R\). For any nonzero analytic germ vanishing at
\(0\), the identity arc gives \(L_0(f)=\ord f'\), including exponent zero
when the zero of \(f\) is simple.

\begin{example}\label{ex:real-converse}
Let $f(x,y)=(x^2-y^2)/2$. Its gradient is $(x,-y)$, so
$(\nabla f)^{-1}(0)=\{(0,0)\}$. On the other hand,
$2f(x,y)=(x-y)(x+y)$, and therefore
\[
 f^{-1}(0)=\{y=x\}\cup\{y=-x\}.
\]
Thus an isolated zero of the gradient need not be an isolated zero of
the function.
\end{example}

\section{Real analytic germs with Hessian corank at most one}
\label{sec:real-rank}
Example~\ref{ex:real-converse} shows that an isolated critical point
can lie on a curve of zeros of \(f\). In this setting a rank condition
on the Hessian \(D^2f(0)\) yields a regular arc attaining \(L_0(f)\).

\begin{theorem}\label{thm:real-rank}
Let $f:(\R^n,0)\to(\R,0)$ be real analytic with an isolated critical
point at $0$. If $\operatorname{rank}D^2f(0)\ge n-1$, there exist
an index $i$ and a real analytic arc $\beta$ in $P_i$ with $\ord\beta=1$
such that
\[
 L_0(f)=L_S(f)=L_{P_i}(f)=\ord(\nabla f\circ\beta).
\]
In particular $L_0(f)$ is an integer.
\end{theorem}

\begin{proof}
Put \(H=D^2 f(0)=D(\nabla f)(0)\). If \(H\) is invertible, the real
analytic inverse function theorem gives a local inverse for \(\nabla f\).
The gradient and its inverse are locally Lipschitz and both fix \(0\),
so \(\norm{\nabla f(x)}\asymp\norm{x}\). For every \(i\) the arc
\(\beta_i(t)=(\nabla f)^{-1}(te_i)\) lies in \(P_i\) and satisfies
\(\nabla f(\beta_i(t))=te_i\). Thus \(\norm{\beta_i(t)}\asymp |t|\),
and every coordinate polar attains \(L_0(f)=1\).

It remains to consider \(\operatorname{rank}H=n-1\).
Choose $n-1$ independent rows of $H$ and denote the omitted
index by $i$. Put $u=(f_{x_k})_{k\ne i}$. Some coordinate covector
$dx_j$ lies outside the span of the chosen rows, since the $dx_j$ span
the full dual space. With $t=x_j$ the map $x\mapsto(u,t)$ therefore
has invertible derivative at $0$. Write $X(u,t)$ for its local real
analytic inverse. Then $X(0,0)=0$, $X_j(u,t)=t$, and $X(u,t)\in P_i$
exactly when $u=0$.

Set $h(u,t)=f_{x_i}(X(u,t))$. In the maximum norm the original
gradient has the exact expression
\[
 \norm{\nabla f(X(u,t))}_\infty
        =\max\{\norm{u}_\infty,\abs{h(u,t)}\}.
\]
On the arc $\beta(t)=X(0,t)$ the gradient equals $h(0,t)e_i$.
Since $\beta_j(t)=t$, this arc has order one and is nonzero for $t\ne0$.
Isolation of the critical point now gives $h(0,t)\ne0$ for all small
$t\ne0$. For $m=\ord h(0,\cdot)$, write
$h(0,t)=t^m(a_m+O(t))$ with $a_m\ne0$. The last factor is bounded
above and away from zero in absolute value, so there are $a,b>0$ with
\[
 a\abs{t}^m\le\abs{h(0,t)}\le b\abs{t}^m.
\]
In fact \(m\ge2\). Indeed, differentiating
\(f_{x_k}(\beta(t))=0\) at \(0\) for each \(k\ne i\) shows that the
chosen \(n-1\) Hessian rows annihilate \(\beta'(0)\). They span the
row space, so the omitted row annihilates it as well. This says exactly
that the derivative of \(h(0,t)=f_{x_i}(\beta(t))\) at \(t=0\) is zero.

To obtain the estimate at points off the arc, choose a small product
of intervals whose closure lies in the $(u,t)$ chart. Then $D_u h$ is
bounded there. By the fundamental theorem of calculus,
\[
 h(u,t)-h(0,t)=\int_0^1 D_u h(su,t)\,u\,ds ,
\]
so the absolute difference is at most $K\norm{u}_\infty$ for a fixed $K$.
It follows that
\[
 a\abs{t}^m\le\abs{h(0,t)}
       \le\abs{h(u,t)}+K\norm{u}_\infty\le(1+K)\norm{\nabla f(X(u,t))}_\infty.
\]
Also $\norm{\nabla f(X(u,t))}_\infty\ge\norm{u}_\infty\ge\norm{u}_\infty^m$ when
$\norm{u}_\infty\le1$. Thus
\[
 \norm{\nabla f(X(u,t))}_\infty\ge c\max\{\norm{u}_\infty,\abs{t}\}^{m}
\]
for some $c>0$. On a smaller box the derivative of $X$ is bounded,
so integration on the segment from $(0,0)$ to $(u,t)$ gives
\[
 \norm{X(u,t)}_\infty\le C\max\{\norm{u}_\infty,|t|\}.
\]
Hence $\norm{\nabla f(x)}_\infty\ge c C^{-m}\norm{x}_\infty^m$, so
$L_0(f)\le m$. On $\beta$ the order quotient is $m/1=m$, since
$\nabla f(\beta(t))=h(0,t)e_i$ and $\ord\beta=1$. Restriction to
$S$, $P_i$ and $\beta$ gives $m\le L_{P_i}(f)\le L_S(f)\le L_0(f)$.
Thus $L_0(f)=m$ is an integer, the degree of the first nonzero Taylor
term of $h(0,t)$.
\end{proof}

\begin{example}\label{ex:rank-sharp}
Consider the following real homogeneous cubic and its derivatives:
\begin{gather*}
 q(x,y)=(x+y)(x^2+y^2),\\
 A=q_x=(x+y)^2+2x^2,\qquad B=q_y=(x+y)^2+2y^2.
\end{gather*}
Each of $A$ and $B$ vanishes over $\R$ only at $(0,0)$. Thus the critical
point is isolated, $D^2q(0)=0$, and both coordinate polars consist
of the origin. There is no nonconstant real arc in either polar.

In dimension $n\ge3$ let $z=(z_3,\ldots,z_n)$ and set
\[
 f_n(x,y,z)=q(x,y)+\sum\limits_{k=3}^{n}z_k^2.
\]
Its gradient is $(A,B,2z)$ and its Hessian at $0$ has rank $n-2$.
Put $r=\norm{(x,y,z)}_\infty\le1$. The bounds
$A\ge2x^2$, $B\ge2y^2$ and $2\norm{z}_\infty\ge2\norm{z}_\infty^2$ imply
that $\norm{\nabla f_n}_\infty\ge2r^2$. On $(t,-t,0)$ the
gradient is $(2t^2,2t^2,0)$, so $L_0(f_n)=2$. The same calculation with
the $z$ coordinates omitted gives $L_0(q)=2$ in dimension two.

For $f_n$ the first two polars consist of the origin. For each
$k\ge3$, the equations defining $P_k$ force $x=y=0$ and $z_j=0$ for
$j\ne k$, leaving exactly the $z_k$-axis. Along each such axis the
gradient norm is $2\abs{z_k}$, whence $L_S(f_n)=1<2$.
In every dimension $n\ge2$, attainment on $S$ can therefore fail when
the Hessian has rank $n-2$, so the lower bound $n-1$ in
Theorem~\ref{thm:real-rank} is optimal.
\end{example}

\enlargethispage{2\baselineskip}

\end{document}